\documentclass[12pt,a4paper,twopage]{article}

\makeatletter \@addtoreset{equation}{section} \makeatother

\let \parsign \S

\usepackage{amssymb}
\usepackage{amsthm}
\usepackage{amsmath}

\renewcommand{\S}{\parsign}
\newtheorem {theorem}     {Theorem}

\newtheorem {lemma} {Lemma}

\begin{document}

\begin{flushleft}
\end{flushleft}

 \begin{center}
 {\Large  On supports of smooth functions with vanishing $m$th 
   differences of step $1/m$.}
\end{center}

 \begin{center}
{\large Valery V. Volchkov, Vitaly V. Volchkov}
\end{center}

\begin{center}
{\bf Abstract}
\end{center}
A description is obtained of the sets $K \subset [0,1]$ that can occur
as supports of functions $f\in C^{\infty}(\mathbb{R})$ whose $m$th
  differences with step $1/m$ vanish at zero. In particular, it
is shown that the Brutman--Passow problem on divided differences has
nontrivial solutions in the class $C^{\infty}[0,1]$.

\begin{flushleft}
\end{flushleft}

\begin{center}
 {\bf\S~1. Introduction}
\end{center}

Let $\mathbb{N}$ and $\mathbb{Z}_+$ be the sets of positive integers
and non-negative integers, respectively. For $m\in\mathbb{N}$, let
$f[x_0,x_1,\ldots,x_m]$ denote the $m$th divided difference of a
function $f$ given at pairwise distinct points $x_0,x_1,\ldots,x_m$
of the real axis $\mathbb{R}$, i.e.
\begin{equation}\label{eq 1}
 f[x_0,x_1,\ldots,x_m]= \sum_{k=0}^{m}\frac{f(x_k)}{\underset{s\ne k}{\prod\limits_{s=0}^{m}} (x_k-x_s)}
\end{equation}
(see~\cite[Ch.~1, \S~4, formula~(48)]{Gelfond}).  Suppose that $f\in C[0,1]$,
 \begin{equation}\label{eq 2}
 f(0)=0\quad \mbox{and}\quad f\left[0,\frac{1}{m},\ldots,\frac{m-1}{m}, 1\right]=0\quad \mbox{for all}\quad
 m\in\mathbb{N}.
\end{equation}
Does it follow that
\begin{equation}\label{eq 3}
  f(x)=0\quad \mbox{for every}\quad x\in [0,1]?
\end{equation}
This question, raised in 1997 in the paper~\cite{BrutPass}, became known as the Brutman--Passow
problem on divided differences. 

For equally spaced nodes
$$
 x_0, x_0+h,\ldots, x_0+mh\quad (h>0)
$$
the divided difference~(\ref{eq 1}) is related to the finite difference
 $$
  \Delta_{h}^{m}f(x_0)=\sum_{k=0}^{m}(-1)^{m-k}\binom{m}{k} f(x_0+kh)
$$
by the formula
$$
   f[x_0, x_0+h,\ldots, x_0+mh]=\frac{\Delta_{h}^{m}f(x_0)}{m!h^m}
$$
(see~\cite[Ch.~1,   \S~3.1]{Gelfond}); hence condition~(\ref{eq 2}) is equivalent to the
equalities
\begin{equation}\label{eq 4}
  f(0)=0,\quad  \Delta_{\frac{1}{m}}^{m}f(0)=0,\quad  m\in\mathbb{N}.
\end{equation}

It is easy to see that in the class of polynomials system~(\ref{eq 4}) has only the trivial
solution. As noted in~\cite{KonyaginPopov}, B.~Boyanov proved that the implication  (\ref{eq 4})
$\Rightarrow$ (\ref{eq 3})  holds under the assumption that the function $f$ is analytic in the
ellipse
$$
   \frac{(x-\frac{1}{2})^2}{\left(\frac{17}{16}\right)^2}+
   \frac{y^2}{\left(\frac{15}{16}\right)^2}<1.
$$
S.V.~Konyagin and A.Yu.~Popov strengthened this result by showing, in particular, that for an
affirmative answer to the question of L.~Brutman and E.~Passow it suffices to require that the
function $f$ be analytic in some neighborhood of the ellipse
$$
  4\left(x-\frac{1}{2}\right)^2 +
    9y^2\leqslant 1
$$
(see~\cite[Corollary~2]{KonyaginPopov}). The proof of Corollary~2 in~\cite{KonyaginPopov} is based
on the expansion of $f$ in a series of polynomials biorthogonal to the system of functionals
  $$
   l_0(f)=f(0),\quad  l_m(f)=\Delta_{\frac{1}{m}}^{m}f(0),\quad  m\in\mathbb{N},
$$
which is equivalent to the basis property of certain systems in spaces of analytic functions
(see~\cite[Theorems~1, 4]{KonyaginPopov}). In the general case, the Brutman--Passow problem
remained open until the present paper.

In this paper we prove that conditions~(\ref{eq 4}) can hold for nonzero functions $f$ of the class
$C^{\infty}[0,1]$.
Moreover, the sets $K\subset [0,1]$ that can occur as supports of
functions $f\in C^{\infty}(\mathbb{R})$ satisfying the condition
$S_m(f) = 0$, $m \in \mathbb{N}$, will be characterized.

The main result of this paper is the following theorem.

\begin{theorem}\label{th 1}
For a set $K \subset [0,1]$, the following assertions are equivalent.

     {\rm{(i)}} There exists a real-valued function $f \in C^{\infty}(\mathbb{R})$
     such that $\operatorname{supp} f = K$ and $S_m(f) = 0$ for all
     $m \in \mathbb{N}$.

     {\rm{(ii)}}  $K = \overline{\operatorname{Int} K}$.
\end{theorem}

Here, as usual, $\operatorname{Int} K$ denotes the interior of the set
$K$ in $\mathbb{R}$, and $\overline{\operatorname{Int} K}$ denotes the
closure of $\operatorname{Int} K$ in $\mathbb{R}$.

The proof of Theorem~\ref{th 1} will be given in \S~4 below. Note that implication  $(\mathrm{i}) \Rightarrow (\mathrm{ii})$  follows from the fact that the support of every function  $f \in C(\mathbb{R})$ coincides with the closure of its interior. The main content of Theorem~\ref{th 1} is implication $(\mathrm{ii}) \Rightarrow (\mathrm{i})$, whose proof makes use of  auxiliary statements contained in \S\S~2 and~3.

\begin{center}
 {\bf\S~2. Auxiliary constructions and estimates}
\end{center}

Throughout the sequel $m \in \mathbb{N}$ and $k \in \{0, \ldots, m\}$. Set
\begin{equation*}
\lambda_{m,k} = \frac{1}{2^m} \binom{m}{k},
\end{equation*}
then
\begin{equation}\label{eq 2.W}
\lambda_{m,k} = \lambda_{m,m-k} \quad \text{and}\quad \quad \sum_{k=0}^{m} \lambda_{m,k} = 1.
\end{equation}
Define on $[0,1]$ the function
\begin{equation}\label{eq 2.B}
h(t) = t \ln(2t) + (1-t) \ln(2(1-t)), \quad t \in (0,1),
\end{equation}
extending it by continuity to the endpoints of the interval.

\begin{lemma}\label{lm 2.A}
For all $m \in \mathbb{N}$ and $k \in \{0, \dots, m\}$ the following estimates hold:
\begin{equation}\label{eq 2.A}
(m+1)^{-1} e^{-m h(k/m)} \leqslant \lambda_{m,k} \leqslant e^{-m h(k/m)}.
\end{equation}
\end{lemma}
\begin{proof}
In the case $k \in \{0, m\}$ we have
\begin{equation*}
h(0) = h(1) = \ln 2 \quad \text{and} \quad \lambda_{m,0} = \lambda_{m,m} = 2^{-m},
\end{equation*}
so that~\eqref{eq 2.A} is obvious. Now let $0 < k < m$. Set
\begin{equation}\label{eq 2.C}
a_j = \binom{m}{j} \left( \frac{k}{m} \right)^j \left( 1 - \frac{k}{m} \right)^{m-j}, \quad j \in
\{0, \dots, m\},
\end{equation}
then
\begin{equation}\label{eq 2.D}
\sum_{j=0}^{m} a_j = 1.
\end{equation}
Moreover, it follows from~\eqref{eq 2.B} that
\begin{equation}\label{eq 2.E}
a_k = \lambda_{m,k} e^{m h(k/m)}.
\end{equation}
Further, for $j \leqslant m-1$ relation~\eqref{eq 2.C} yields the identity
\[
\frac{a_{j+1}}{a_j} = \frac{m-j}{j+1} \, \frac{k}{m-k}.
\]
This ratio decreases in $j$; moreover, at $j = k-1$ it is greater than one, and at $j = k$ it is
less than one. Hence
\[
a_k = \max_{0 \leqslant j \leqslant m} a_j,
\]
and estimates
\[
(m+1)^{-1} \leqslant a_k \leqslant 1
\]
follow from~\eqref{eq 2.D}. Combining this with~\eqref{eq 2.E}, we obtain~\eqref{eq 2.A}, which
proves Lemma~\ref{lm 2.A}.
\end{proof}

\begin{lemma}\label{lm 2.B}
Let $a, c > 0$, $n \in \mathbb{N}$, and
$$n \geqslant 2^{48} c^{-4} + 1.$$
Then the half-open interval $(a, a + c n^{3/4}]$ contains a natural number coprime to $n$.
\end{lemma}
\begin{proof}
Let $b = a + c n^{3/4}$, and let $p_1, \dots, p_\nu$ be all the distinct prime divisors of $n$. For
any $J \subset \{1, \dots, \nu\}$ set
\[
d_J = \prod_{j \in J} p_j \quad \text{with} \quad d_\varnothing = 1.
\]
The number of integers divisible by $d_J$ in the half-open interval $(a, b]$ equals
$$\left[\frac{b}{d_J} \right] - \left[ \frac{a}{d_J} \right],$$
where $[ \cdot ]$ denotes the integer part. This quantity differs from
$\displaystyle\frac{b-a}{d_J}$ by at most one in absolute value. By the inclusion--exclusion
formula, the number of integers coprime to $n$ in $(a, b]$ is at least
\begin{equation}\label{eq 2.F}
(b-a) \prod_{j=1}^{\nu} \left(1 - \frac{1}{p_j}\right) - 2^{\nu} \geqslant (b-a) 2^{-\nu} -
2^{\nu}.
\end{equation}
Furthermore, for $p_j \geqslant 16$ we have $2 \leqslant p_j^{1/4}$, while there are exactly six
primes smaller than $16$. It follows that
\[
2^{\nu} \leqslant 2^6 n^{1/4},
\]
since $$\prod_{j=1}^{\nu} p_j \leqslant n.$$ Taking into account that $b-a = c n^{3/4}$, we
conclude from~\eqref{eq 2.F} that the required quantity is at least
\[
c n^{3/4} 2^{-\nu} - 2^{\nu} \geqslant c 2^{-6} n^{1/2} - 2^6 n^{1/4}.
\]
For the values of $n$ specified in the lemma, the right-hand side of the last inequality is
positive, which yields the desired assertion.
\end{proof}

Note that Lemma~\ref{lm 2.B} can be substantially strengthened by
estimating the left-hand side of inequality~\eqref{eq 2.F} using known
results on the distribution of prime numbers (see, e.g.,
\cite[Ch.~1, \S~4]{Prahar}). Note also that the left-hand
side of~\eqref{eq 2.F} is explicitly expressed in terms of well-known
functions of number theory: the Euler function $\varphi(n)$ and the
function $\nu(n)$, which counts the number of distinct prime divisors
of~$n$. For our purposes, however, the simpler formulation of
Lemma~\ref{lm 2.B} given above is sufficient.

We now fix a nonempty open interval $I \subset (0, 1/2)$ and choose $x_0 \in I$ and $\varepsilon > 0$ so
that $[x_0 - 4\varepsilon, x_0 + \varepsilon] \subset I$. Let a number $N_1 = N_1(\varepsilon)$
satisfy
\begin{equation}\label{eq 2.G}
N_1 > 1 + 2^{48} 10^8 \quad \text{and} \quad \frac{101}{100 \, N_1^{1/4}} + \frac{1}{N_1^{3}} <
\varepsilon.
\end{equation}
Applying Lemma~\ref{lm 2.B} with $c = \displaystyle\frac{1}{100}$ and $n > N_1$ to the half-open
interval
\[
\left( n x_0 - \frac{101}{100} n^{3/4},\ n x_0 - n^{3/4} \right]
\]
we obtain that this interval contains a natural number coprime to $n$. We fix one of these numbers,
denote it by $k_n$, and set $x_n = k_n / n$. Then it follows from~\eqref{eq 2.G} that
\begin{equation}\label{eq 2.AA}
\left[ x_n - \frac{1}{n^{3}},\ x_n + \frac{1}{n^{3}} \right] \subset (x_0 - \varepsilon, x_0)
\end{equation}
and
\begin{equation}\label{eq 2.S}
n^{-1/4} \leqslant x_0 - x_n \leqslant \frac{101}{100} n^{-1/4}
\end{equation}
for all $n > N_1$.

Next, consider a function $\omega \in C^{\infty}(\mathbb{R})$ such that
$$
\operatorname{supp} \omega = [-1,1], \quad 0 \leqslant \omega \leqslant 1\quad\text{and}\quad
\omega(0)=1.
$$
For instance, the function
\[
\omega(t) = \exp\left(1 - \frac{1}{1-t^2}\right), \quad t \in (-1,1),
\]
extended by zero to the entire real line, satisfies these conditions. For $n > N_1$ set
\begin{equation}\label{eq 2.H}
b_n(t) = \omega\left(n^3(t-x_n)\right), \quad t \in \mathbb{R}.
\end{equation}
As usual, for a bounded function $u: \mathbb{R} \to \mathbb{R}$ we use the notation
\[
\|u\|_{\infty} = \sup_{t \in \mathbb{R}} |u(t)|.
\]
Also set
\begin{equation}\label{eq 2.K}
L_m(f) = \frac{1}{2^m} \sum_{j=0}^{m} (-1)^j \binom{m}{j} f\left(\frac{j}{m}\right)
\end{equation}
for $m \in \mathbb{N}$ and any function $f$ on $[0,1]$.

\begin{lemma}\label{lm 2.C}
Let $n > N_1$ and $m \in \mathbb{N}$. Then:

{\rm{(i)}} $\operatorname{supp} b_n \subset [x_n - n^{-3}, x_n + n^{-3}]$;

{\rm{(ii)}} $\|b_n^{(r)}\|_{\infty} \leqslant n^{3r} \|\omega^{(r)}\|_{\infty}$ for all $r \in
\mathbb{Z}_{+}$;

{\rm{(iii)}} $L_n(b_n) = (-1)^{k_n} \lambda_{n,k_n} \neq 0$;

{\rm{(iv)}} if $m < 2n$ and $m \neq n$, then
\[
L_m(b_n) = 0 \quad \text{and} \quad b_n\!\left(\frac{k}{m}\right) = 0
\]
for every $k \in \{0, \dots, m\}$.
\end{lemma}
\begin{proof}
Assertions (i) and (ii) follow immediately from~\eqref{eq 2.H} and the properties of $\omega$.
Further, since $n^{-1} > n^{-3}$, we have $b_n(x_n) = 1$ and
$$
b_n\!\left(\frac{j}{n}\right) = 0 \quad \text{whenever} \quad j \in \{0, \dots, n\}, \quad j \neq n
x_n.
$$
Combining this with~\eqref{eq 2.K} yields~(iii). To prove~(iv), note that $x_n \neq
\displaystyle\frac{k}{m}$ for any integer $k$. Indeed, otherwise the number $m$ would be divisible
by $n$ by the coprimality of $k_n$ and $n$, which is impossible for $m < 2n$ and $m \neq n$. Hence
the number $k n - k_n m$ is a nonzero integer, and therefore
\[
\left| x_n - \frac{k}{m} \right| \geqslant \frac{1}{m n} > \frac{1}{2 n^2} > \frac{1}{n^3}.
\]
This together with~(i) implies~(iv), and Lemma~\ref{lm 2.C} is proved.
\end{proof}

Next, we put
$$
\alpha = -h'(x_0).
$$

\begin{lemma}\label{lm 2.D}
  There exists a number $N_2 > N_1$, depending only on $x_0$ and~$\varepsilon$, such that for every $n > N_2$ the following estimates hold:
\begin{equation}\label{eq 2.P}
h(x_n) \leqslant h(x_0) + \frac{21}{20} \alpha n^{-1/4},
\end{equation}
\begin{equation}\label{eq 2.Q}
h(t) \geqslant h(x_0) + \frac{99}{100} \alpha n^{-1/4}, \quad t \in \operatorname{supp} b_n.
\end{equation}
\end{lemma}
\begin{proof}
Differentiating, we obtain
\begin{equation}\label{eq 2.R}
h'(u) = \ln \frac{u}{1-u} \quad \text{and} \quad h''(u) = \frac{1}{u(1-u)} > 0, \quad u \in (0,1).
\end{equation}
Consider the function
\[
h_0(t) = h(x_0 - t), \quad t \in [0, 4\varepsilon].
\]
It follows from~\eqref{eq 2.R} that $h_0$ is convex and
\begin{equation}\label{eq 2.T}
h_0'(t) \geqslant h_0'(0) = \alpha = \ln \frac{1-x_0}{x_0} > 0.
\end{equation}
Then, by continuity, in a sufficiently small neighborhood of zero
$$
h_0'(t) \leqslant \frac{103}{100} \alpha.
$$
Integrating this inequality over $[0, x_0 - x_n]$ and applying~\eqref{eq 2.S}, we obtain~\eqref{eq
2.P} for all sufficiently large $n$.

Further, if $t \in \operatorname{supp} b_n$, then assertion~(i) of Lemma~\ref{lm 2.C} and~\eqref{eq
2.S} give
\[
x_0 - t \geqslant x_0 - x_n - n^{-3} \geqslant n^{-1/4} - n^{-3} \geqslant \frac{99}{100} n^{-1/4}
\]
for all sufficiently large $n$. Integrating inequality~\eqref{eq 2.T} over the interval $[0, x_0 -
t]$, we obtain~\eqref{eq 2.Q}.
\end{proof}

 \begin{lemma}\label{cor 2.Z}
Let $m > n > N_2$ and
$$
\gamma = \alpha \left( \frac{99}{100} 2^{1/4} - \frac{21}{20} \right).
$$
Then
\begin{equation}\label{eq 2.KK}
\left| \frac{L_m(b_n)}{L_m(b_m)} \right| \leqslant (m+1)^2 e^{-\gamma m^{3/4}}.
\end{equation}
\end{lemma}
\begin{proof}
Observe that $\gamma > 0$ (see~\eqref{eq 2.T}). By assertion~(iii) of Lemma~\ref{lm 2.C} and the
estimates~\eqref{eq 2.A} and~\eqref{eq 2.P}, we have
\begin{equation}\label{eq 2.M}
|L_m(b_m)| \geqslant (m+1)^{-1} \exp\!\left( -m h(x_0) - \frac{21}{20} \alpha m^{3/4} \right).
\end{equation}
Further, according to~\eqref{eq 2.K},
\begin{equation}\label{eq 2.L}
|L_m(b_n)| \leqslant \sum_{j=0}^{m} \lambda_{m,j} \left| b_n\!\left(\frac{j}{m}\right) \right| =
\sum_{j \in E} \lambda_{m,j} \left| b_n\!\left(\frac{j}{m}\right) \right|,
\end{equation}
where
$$
E = \left\{ j \in \mathbb{Z}_{+} : \frac{j}{m} \in \operatorname{supp} b_n \right\}.
$$
The set $E$ contains at most $m+1$ elements, so that~\eqref{eq 2.L}, \eqref{eq 2.A}, and~\eqref{eq
2.Q} give
\begin{equation}\label{eq 2.N}
|L_m(b_n)| \leqslant (m+1) \|b_n\|_{\infty} \exp\!\left( -m h(x_0) - \frac{99}{100} \alpha m
n^{-1/4} \right).
\end{equation}
Moreover, $L_m(b_n) = 0$ for $n < m < 2n$ (see assertion~(iv) of Lemma~\ref{lm 2.C}). If $m
\geqslant 2n$, then $m n^{-1/4} \geqslant 2^{1/4} m^{3/4}$. Since $\|b_n\|_{\infty} = 1$
(see~\eqref{eq 2.H}), this together with~\eqref{eq 2.N} and~\eqref{eq 2.M} yields the desired
assertion.
\end{proof}

\begin{lemma}\label{lm 2.E}
Let $N \in \mathbb{N}$, and let a sequence of real numbers $\{c_m\}_{m=N}^{\infty}$ satisfy the
inequalities
\begin{equation}\label{eq 2.U}
|c_m| \leqslant B_m + \sum_{n=N}^{m-1} A_{m,n} |c_n|,
\end{equation}
where $A_{m,n} \geqslant 0$,
$$
\beta_m = \sum_{n=N}^{m-1} A_{m,n} \leqslant \frac{1}{2}
$$
and $0 \leqslant B_m \leqslant B$. Then
\begin{equation}\label{eq 2.V}
|c_m| \leqslant  B_m + 2B \beta_m  
\end{equation}
for all $m \geqslant N$.
\end{lemma}
\begin{proof}
For $m = N$ the summation in~\eqref{eq 2.U} is taken over an empty set of indices $n$, so that
$|c_m| \leqslant B_m$ and~\eqref{eq 2.V} holds. Let $m > N$, and suppose the inequality $|c_n|
\leqslant 2B$ holds for all $N \leqslant n \leqslant m-1$. Then it follows from~\eqref{eq 2.U} that
\[
|c_m| \leqslant B_m + 2B \beta_m \leqslant B + B = 2B.
\]
Thus, by induction, $|c_m| \leqslant 2B$ for all $m \geqslant N$. This inequality together
with~\eqref{eq 2.U} also implies $|c_m| \leqslant B_m + 2B \beta_m$, and Lemma~\ref{lm 2.E} is
proved.
\end{proof}

\begin{center}
 {\bf\S~3. The Main Lemma}
\end{center}

 \begin{lemma}\label{lm 2.F}
For any nonempty open set $\mathcal{U} \subset (0,1)$ there exists a nonzero real-valued function $f \in
C^{\infty}(\mathbb{R})$ such that $\operatorname{supp} f \subset \mathcal{U}$ and $S_m(f) = 0$ for
every $m \in \mathbb{N}$.
\end{lemma}
\begin{proof}
It suffices to construct a function with the stated properties in the case where $\mathcal{U} = I$,
with $I$ an interval contained in $(0, 1/2)$. Indeed, $\mathcal{U}$ always contains a nonempty
interval lying entirely on one side of $1/2$. If such an interval is contained in $(1/2, 1)$, it is
enough to consider the function $f(1-t)$ instead of $f(t)$ and apply the first identity
in~\eqref{eq 2.W}.

We repeat the argument of~\S~2, choosing numbers $x_0 \in I$ and $\varepsilon > 0$ so that
\begin{equation*}
[x_0 - 4\varepsilon, x_0 + \varepsilon] \subset I.
\end{equation*}
Let a number $N_1 = N(\varepsilon)$ satisfy~\eqref{eq 2.G}, and let a number $N_2 = N_2(x_0, \varepsilon) > N_1$ be chosen as in Lemma~\ref{lm 2.D}.
Choose now $N > N_2$ so that
\begin{equation}\label{eq 3.E}
(m+1)^3 e^{-\gamma m^{3/4}} \leqslant \frac{1}{2} \quad \text{for all}\quad m \geqslant N,
\end{equation}
where $\gamma > 0$ is the constant from Lemma~\ref{cor 2.Z}.
Consider a nonzero real-valued function $g \in C^{\infty}(\mathbb{R})$ such that $\operatorname{supp} g \subset (x_0 - 3\varepsilon, x_0 - 2\varepsilon)$ and
\begin{equation}\label{eq 3.A}
g\!\left(\frac{k}{m}\right) = 0 \quad \text{for all}\quad m < N,\quad k \in \{0, \dots, m\}.
\end{equation}
By virtue of~\eqref{eq 2.AA}, assertion~(i) of Lemma~\ref{lm 2.C} implies that
\begin{equation}\label{eq 3.L}
\operatorname{supp} g \cap \operatorname{supp} b_n = \varnothing \quad \text{for all}\quad n \geqslant N.
\end{equation}
If $t \in \operatorname{supp} g$, then~\eqref{eq 2.T} yields
\begin{equation}\label{eq 3.C}
h(t) \geqslant h(x_0 - 2\varepsilon) = \alpha + \sigma
\end{equation}
for some $\sigma > 0$. Using~\eqref{eq 2.K} and~\eqref{eq 3.A}, for every $m \geqslant 1$ we obtain
\begin{equation}\label{eq 3.B}
|L_m(g)| \leqslant \sum_{j=0}^{m} \lambda_{m,j} \left| g\!\left(\frac{j}{m}\right) \right| = \sum_{j \in M} \lambda_{m,j} \left| g\!\left(\frac{j}{m}\right) \right|,
\end{equation}
where $$M = \left\{ j \in \mathbb{Z}_{+} : \frac{j}{m} \in \operatorname{supp} g \right\}.$$
The set $M$ contains at most $m+1$ elements; therefore, from~\eqref{eq 3.B}, \eqref{eq 2.A}, \eqref{eq 3.A}, and~\eqref{eq 3.C} we find
\begin{equation*} 
|L_m(g)| \leqslant \|g\|_{\infty} (m+1) e^{-(\alpha+\sigma)m}, \quad m \in \mathbb{N},
\end{equation*}
and moreover $L_m(g) = 0$ for $m < N$. Combining this with~\eqref{eq 2.M}, we arrive at the estimate
\begin{equation*}
\left| \frac{L_m(g)}{L_m(b_m)} \right| \leqslant B_m,
\end{equation*}
where
\begin{equation}\label{eq 3.H}
B_m = \|g\|_{\infty} (m+1)^2 e^{-\sigma m + \frac{21}{20} \alpha m^{3/4}}, \quad m \in \mathbb{N}.
\end{equation}
We now define a sequence $\{c_m\}_{m=N}^{\infty}$ of real numbers by setting
\begin{equation*}
c_N = -\frac{L_N(g)}{L_N(b_N)}
\end{equation*}
and
\begin{equation*}
c_m = -\frac{L_m(g) + \sum\limits_{n=N}^{m-1} c_n L_m(b_n)}{L_m(b_m)} \quad \text{for}\quad m > N
\end{equation*}
(note that $L_m(b_m) \neq 0$ for all $m \geqslant N$ by assertion~(iii) of Lemma~\ref{lm 2.C}). Put
\begin{equation*}
A_{m,n} = \frac{|L_m(b_n)|}{|L_m(b_m)|};
\end{equation*}
then it follows from~\eqref{eq 3.E} and \eqref{eq 2.KK} that
\begin{equation}\label{eq 3.K}
\sum_{n=N}^{m-1} A_{m,n} \leqslant (m+1)^3 e^{-\gamma m^{3/4}} \leqslant \frac{1}{2}, \quad m \geqslant N.
\end{equation}
Hence the sequence $\{c_m\}_{m=N}^{\infty}$ satisfies the hypotheses of Lemma~\ref{lm 2.E} with the constants $B_m$ defined in~\eqref{eq 3.H}. From Lemma~\ref{lm 2.E} and~\eqref{eq 3.K} we obtain the estimate
\begin{equation*}
|c_m| \leqslant B_m + 2B (m+1)^3 e^{-\gamma m^{3/4}}, \quad m \geqslant N.
\end{equation*}
In particular, in view of~\eqref{eq 3.H},
\begin{equation*}
c_m = O(m^{-D}) \quad \text{for every}\quad D > 0.
\end{equation*}
Then the series
\begin{equation*} 
g + \sum_{n=N}^{\infty} c_n b_n
\end{equation*}
converges uniformly on $\mathbb{R}$ to some function $f \in C^{\infty}(\mathbb{R})$ with support contained in $I$ (see assertion~(ii) of Lemma~\ref{lm 2.C}). Condition~\eqref{eq 3.L} shows that $f(t) = g(t)$ for $t \in \operatorname{supp} g$, so the function $f$ is nonzero.

If $m < N$, then from~\eqref{eq 3.A} and assertion~(iv) of Lemma~\ref{lm 2.C} we see that
\begin{equation*}
L_m(f) = L_m(g) + \sum_{n=N}^{\infty} c_n L_m(b_n) = 0.
\end{equation*}
Let now $m \geqslant N$. By the definition of the sequence $\{c_m\}_{m=N}^{\infty}$, we have
\begin{equation*}
L_m\!\left(g + \sum_{n=N}^{m} c_n b_n\right) = 0.
\end{equation*}
Then, for every $q > m$, the following identity holds: 
$$
L_m \left(g + \sum_{n=N}^{q} c_n b_n\right) = L_m \left(\sum_{n=m+1}^{q} c_n b_n\right) =
 $$
 $$
 = \sum_{n=m+1}^{q} c_n L_m(b_n) = 0
$$
by assertion~(iv) of Lemma~\ref{lm 2.C}. Passing to the limit in the last identity as $q \to +\infty$, we conclude that $L_m(f) = 0$ for $m \geqslant N$ as well.
Thus, the function $f$ satisfies all the required conditions, and Lemma~\ref{lm 2.F} is proved.
\end{proof}

 \begin{center}
 {\bf\S~4. Proof of Theorem~\ref{th 1}}
\end{center}

As already noted in~\S~1, the implication  $(\mathrm{i}) \Rightarrow (\mathrm{ii})$ in  Theorem~\ref{th 1} follows from the fact that the support of every function  $f \in C(\mathbb{R})$ coincides with the closure of its interior.
 To prove this statement, note that
  it follows from the continuity of $f$
that the set
\[
V = \{ t \in \mathbb{R} : f(t) \neq 0 \}
\]
is open. For $K = \operatorname{supp} f$ we have $K = \overline{V}$ and
$V \subset \operatorname{Int} K$, hence
\[
K \subset \overline{\operatorname{Int} K}.
\]
Since $K$ is closed, it follows that $K = \overline{\operatorname{Int} K}$.

We now prove the implication $(\mathrm{ii}) \Rightarrow (\mathrm{i})$.
Let $K$ be a nonempty subset of the interval $[0,1]$ such that
$K = \overline{\operatorname{Int} K}$. Then $\operatorname{Int} K \neq
\varnothing$ and $\operatorname{Int} K \subset (0,1)$. Let
$I_1, I_2, \dots$ be the sequence of all open intervals with rational
endpoints whose closures are contained in $\operatorname{Int} K$. We
will show that there exists a sequence of real-valued functions
$f_j \in C^{\infty}(\mathbb{R})$ and a sequence of numbers
$\xi_j \in I_j$, $j = 1, 2, \dots$, satisfying the following conditions:

    1) $\operatorname{supp} f_j \subset I_j$, $S_m(f_j) = 0$ for all
    $m \in \mathbb{N}$, and $\| f_j^{(r)} \|_\infty \leqslant 2^{-j}$
    for $0 \leqslant r \leqslant j$;

    2) $f_j(\xi_i) = 0$ if $i < j$, and
    \[
        F_j(\xi_j) = \sum_{i=1}^{j} f_i(\xi_j) \neq 0.
    \]
Indeed, for $j=1$ conditions~1) and~2) hold for some $f_1$ and $\xi_1$
by Lemma~\ref{lm 2.F} applied to $\mathcal{U} = I_1$.

Suppose that $j\geqslant 2$ and that functions $f_1, \dots, f_{j-1}$
and numbers $\xi_1, \dots, \xi_{j-1}$ satisfying~1) and~2) have been
defined. If $F_{j-1}(\xi) \neq 0$ for some $\xi \in I_j$, we set
$f_j = 0$ and $\xi_j = \xi$. Then conditions~1) and~2) hold for this
$j$. In the case where $F_{j-1}$ is identically zero on $I_j$, choose
a nonempty open interval $I_{j,0}$ whose closure is contained in $I_j$
and contains none of the points $\xi_1, \dots, \xi_{j-1}$. By
Lemma~\ref{lm 2.F}, there exists a nonzero function
$f_{j,0} \in C^{\infty}(\mathbb{R})$ such that
$\operatorname{supp} f_{j,0} \subset I_{j,0}$ and $S_m(f_{j,0}) = 0$
for all $m \in \mathbb{N}$. Now set
\[
f_j = \eta_j f_{j,0},
\]
where
\[
\eta_j = \frac{2^{-j}}{1 + \underset{0 \leqslant r \leqslant j}{\max}\,  \| f_{j,0}^{(r)} \|_\infty}.
\]
Then $f_j$ satisfies~1). Choose $\xi_j \in I_{j,0}$ such that
$f_{j,0}(\xi_j) \neq 0$. Since in the case under consideration
$F_{j-1}(\xi_j) = 0$, we obtain
\[
F_j(\xi_j) = F_{j-1}(\xi_j) + f_j(\xi_j) = \eta_j f_{j,0}(\xi_j) \neq 0.
\]
Moreover, $f_j(\xi_i) = 0$ for $i < j$, since all such $\xi_i$ lie
outside the support of~$f_{j,0}$ by construction. Thus, the required
sequences of functions $f_j$ and points $\xi_j$ have been constructed.

Now set
\[
f = \sum_{j=1}^{\infty} f_j.
\]
It follows from the estimates for the derivatives in~1) that
$f \in C^{\infty}(\mathbb{R})$. The remaining conditions in~1) show
that $\operatorname{supp} f \subset K$ and $S_m(f) = 0$ for all
$m \in \mathbb{N}$. By condition~2), $f(\xi_j) = F_j(\xi_j) \neq 0$,
that is, $\xi_j \in I_j \cap \operatorname{supp} f$. Since the set of
the points $\xi_j$ is dense in $\operatorname{Int} K$, it follows that
$K \subset \operatorname{supp} f$. Together with the reverse inclusion,
this yields assertion~(i) of Theorem~\ref{th 1} for $K \neq \varnothing$.
In the case $K = \varnothing$ it suffices to take $f = 0$, and
Theorem~\ref{th 1} is thereby completely proved.

\begin{flushleft}
{\bf Acknowledgments}
\end{flushleft}

The authors are grateful to V.P. Zastavnyi for drawing their attention to the problem under consideration.

\begin{flushleft}
{\bf Funding}
\end{flushleft}

The research of both authors was carried out within
      the framework of the state assignment
(registration numbers FRRE-2026-0015, FREM-2026-0004).

\textit{Valery V. Volchkov}

\textit{Donetsk State University, Donetsk};

\textit{Institute of Applied Mathematics and Mechanics, Donetsk} 

https://orcid.org/0009-0006-9953-728X  

e-mail: valeriyvolchkov@gmail.com

\bigskip

\textit{Vitaly V. Volchkov}

\textit{Donetsk State University, Donetsk};

\textit{Institute of Applied Mathematics and Mechanics, Donetsk} 

https://orcid.org/0000-0003-4274-0034  

 e-mail: volna936@gmail.com 

\end{document}